\documentclass[11pt,reqno]{amsart}

\usepackage[utf8]{inputenc}
\usepackage{amsmath,amssymb,amsthm}
\usepackage{dsfont}
\usepackage[colorlinks=true,linkcolor=red,citecolor=green,urlcolor=blue]{hyperref}

\newcommand{\N}{\mathbb{N}}
\newcommand{\Lip}{\operatorname{Lip}}
\newcommand{\var}{\operatorname{var}}
\newcommand{\one}{\mathds{1}}
\newcommand{\eps}{\varepsilon}

\newtheorem{theorem}{Theorem}
\newtheorem{lemma}[theorem]{Lemma}
\theoremstyle{remark}
\newtheorem{remark}[theorem]{Remark}

\begin{document}

\title[Typical periodic optimization for countable Markov shifts]{Typical periodic optimization\\ for countable Markov shifts}

\author[Wen Huang, Oliver Jenkinson, Leiye Xu, Yuechuan Xu, Yiwei Zhang]{Wen Huang, Oliver Jenkinson, Leiye Xu, Yuechuan Xu, Yiwei Zhang}

\address[W. Huang]{School of Mathematical Sciences, University of Science
and Technology of China, Hefei, Anhui 230026, P.R. China}
\email{wenh@mail.ustc.edu.cn}

\address[O.~Jenkinson]{School of Mathematical Sciences, Queen Mary
University of London, Mile End Road, London, E1 4NS, UK}
\email{o.jenkinson@qmul.ac.uk}

\address[L. Xu]{School of Mathematical Sciences, University of Science and
Technology of China, Hefei, Anhui 230026, P.R. China}
\email{leoasa@mail.ustc.edu.cn}

\address[Y. Xu]{School of Mathematical Sciences, Queen Mary
University of London, Mile End Road, London, E1 4NS, UK}
\email{yuechuan.xu@qmul.ac.uk}

\address[Y.~Zhang]{School of Mathematical Sciences and Big Data, Anhui
University of Science and Technology, Huainan, Anhui 232001, P.R. China}
\email{zhangyw@aust.edu.cn}

\subjclass[2020]{Primary 37B10; Secondary 37A05, 37A99, 37D35}
\keywords{Ergodic optimization, typical periodic optimization, maximizing measure, countable Markov shift, prevalence}

\begin{abstract}
We show that every countable Markov shift with at least one periodic orbit has typical periodic optimization with respect to
the standard symbolic metric: each function in some dense open set of bounded Lipschitz functions has a unique maximizing
measure, and this measure is supported on a periodic orbit. For shifts of finite type this is the theorem of Contreras
which settled a conjecture of Yuan \& Hunt; for infinitely many states, where a function need not have any maximizing
measure, the question had remained open. On the other hand, if infinitely many states occur in the periodic orbits, we show that
the set of bounded Lipschitz functions which have a maximizing measure is not prevalent, so that periodic optimization
is typical in the topological sense but not in the measure-theoretic sense.
\end{abstract}

\maketitle

\section*{Introduction}

Let $T$ be a continuous map of a compact metric space $X$. An invariant probability measure is said to be
\emph{maximizing} for a continuous function $f:X\to\mathbb R$ if no invariant probability measure gives $f$ a larger
integral (see \cite{Boc18, Jen19} for general background on ergodic optimization). Numerical experiments led Hunt \& Ott
\cite{HO96a, HO96b} to conjecture in 1996 that, for chaotic maps, a smooth function which is typical in a
measure-theoretic sense has a maximizing measure supported on a periodic orbit. Yuan \& Hunt \cite{yuanhunt} then
proposed a topological version of this conjecture: if $T$ is uniformly hyperbolic, then each function in some dense open
set of Lipschitz functions on $X$ has a unique maximizing measure, and this measure is supported on a periodic orbit.
This property is now known as \emph{typical periodic optimization}, or \emph{TPO}. The Yuan--Hunt conjecture became one
of the central problems in ergodic optimization. It was open for some fifteen years, during which partial results were
obtained in \cite{Bou01, CLT01, Mor08, QS12}, until it was proved by Contreras \cite{Con16} for expanding maps, in
particular for shifts of finite type, and then by Huang, Lian, Ma, Xu \& Zhang \cite{HLMXZ25} for general uniformly
hyperbolic systems. TPO has since been established for expanding Thurston maps \cite{LZ25}, and for wide classes of
shift spaces on finite alphabets, including all sofic shifts, although it is not a universal phenomenon among shift spaces where periodic orbit measures are dense in the set of all invariant measures (see
\cite{HJXZ26, HJXZbeta}).

All of these results concern compact spaces, on which every continuous function has a maximizing measure.
The natural non-compact analogues of shifts of finite type are countable Markov shifts, in which the set of states may be
countably infinite. They arise as symbolic models of maps with infinitely many branches, such as the Gauss map, and of
many non-uniformly hyperbolic systems, including surface diffeomorphisms with positive entropy (see \cite{Sar13}). On such a shift even a bounded Lipschitz function need not have any maximizing
measure, and ergodic optimization in this setting, which goes back some twenty years, has mainly been concerned with the
question of existence: conditions on the function near infinity under which a maximizing measure exists, and is supported
by a shift of finite type on finitely many states, were given in \cite{BF14, BG10, JMU06}.

The question whether countable Markov shifts have TPO was part of the motivation for \cite{JMU06} and \cite{HJL25}, but
for the usual metric it has remained open, even for the full shift on a countably infinite set of states. The first
results in this direction are due to Garibaldi \& Gomes \cite{GG26}, who showed, for transitive shifts and under certain
further conditions, that a function with a maximizing measure of the above kind can be approximated by functions which
have a unique maximizing measure, supported on a periodic orbit; whether there is a dense open set of such functions was
left open (see \cite[\S 4]{GG26}). On the other hand, for other metrics TPO need not hold: the full shift is the symbolic
model of the Gauss map, for which TPO does not hold in the space of H\"older functions on the unit interval (see
\cite{HJL25}).

In this paper we settle the question for the usual metric: every countable Markov shift which has an invariant
probability measure has TPO (see Theorem~\ref{thm:main}). The shift need not be transitive, and no condition on the
functions near infinity is needed; in particular, the existence of a maximizing measure turns out to be typical. More
generally, if a function $f_0$ is bounded above, but possibly unbounded below, and satisfies a local H\"older condition,
then $f_0+\varphi$ has a unique maximizing measure, supported on a periodic orbit, for all $\varphi$ in some dense open
set of bounded Lipschitz functions (see Theorem~\ref{thm:unbounded}).

For shifts of finite type, a version of the Hunt--Ott conjecture, in terms of the notion of prevalence due to Hunt, Sauer
\& Yorke \cite{HSY92}, was recently proved by Hao, Koval \& Li \cite{HKL26}. We show that, by contrast, if infinitely many
states occur in the periodic orbits of a countable Markov shift, then periodic optimization is not prevalent (see
Theorem~\ref{thm:prevalence}). So for these shifts, with the usual metric, the analogue of the Yuan--Hunt conjecture is
true, but this version of the Hunt--Ott conjecture is false.

\section{Statement of results}

To state our results, let $E\subseteq\N\times\N$ be such that the set
\[
\Sigma:=\{x=(x_i)_{i\in\N}\in\N^{\N}:(x_i,x_{i+1})\in E\text{ for all }i\in\N\}
\]
is non-empty. Together with the shift map $\sigma:\Sigma\to\Sigma$, given by $\sigma(x)_i:=x_{i+1}$, it is a
(one-sided) \emph{countable Markov shift}, and the elements of $\N$ are its \emph{states}. 
We say that $\Sigma$ is \emph{transitive} if, for all states $a$ and $b$ which occur in its points, some point of
$\Sigma$ begins with $a$ and has a later coordinate equal to $b$.
For $\alpha\in(0,1)$,
the usual metric $d_\alpha$ on $\Sigma$ is given by
\[
d_\alpha(x,y):=\alpha^{\min\{i\in\N:x_i\ne y_i\}-1}\qquad\text{for }x\ne y .
\]
Let $\mathcal M(\Sigma,\sigma)$ be the set of $\sigma$-invariant Borel probability measures on $\Sigma$. If
$f:\Sigma\to\mathbb R$ is continuous and bounded above, then $\mu\in\mathcal M(\Sigma,\sigma)$ is a
\emph{maximizing measure} for $f$ if
\[
\int f\,d\mu=\beta(f):=\sup_{\nu\in\mathcal M(\Sigma,\sigma)}\int f\,d\nu .
\]
If $\Sigma$ is not compact then a maximizing measure need not exist, even for a bounded Lipschitz function: if
$\Sigma=\N^{\N}$ and $f(x):=-1/x_1$, then $\beta(f)=0$, but $\int f\,d\mu<0$ for all
$\mu\in\mathcal M(\Sigma,\sigma)$.

Let $\Lip(\Sigma,d_\alpha)$ be the space of bounded Lipschitz functions on $(\Sigma,d_\alpha)$, with the norm
$\|f\|:=\|f\|_\infty+|f|$, where $|f|$ is the Lipschitz constant of $f$. We say that $(\Sigma,\sigma)$ has
\emph{typical periodic optimization (TPO)}
for the metric $d_\alpha$ if each function in some dense
open subset of $\Lip(\Sigma,d_\alpha)$ has a unique maximizing measure, which is supported on a periodic orbit.

\begin{theorem}\label{thm:main}
Every countable Markov shift with at least one periodic orbit has typical periodic optimization for the usual
metric $d_\alpha$, for every $\alpha\in(0,1)$.
\end{theorem}

As $(d_\alpha)^\theta=d_{\alpha^\theta}$ for $\theta\in(0,1]$, this includes the spaces of bounded H\"older
functions. 
The assumption on periodic orbits is necessary, and is equivalent to $\mathcal M(\Sigma,\sigma)\ne\emptyset$: if
$\mu\in\mathcal M(\Sigma,\sigma)$, then by the Poincar\'e recurrence theorem there are $x\in\Sigma$ and $n\in\N$
with $x_{n+1}=x_1$, and then the periodic point
$(x_1\ldots x_n)^\infty:=x_1\ldots x_nx_1\ldots x_n\cdots$ belongs to $\Sigma$.
So, for the usual metric, a countable Markov shift has TPO if and only if it has an invariant probability measure. In
particular, every transitive countable Markov shift has TPO.

Many natural functions on countable Markov shifts are unbounded, and our proof gives the following more general result. For $f:\Sigma\to\mathbb R$ and $n\in\N$ let
\[
\var_n(f):=\sup\{|f(x)-f(y)|:x,y\in\Sigma,\ x_i=y_i\text{ for }1\le i\le n\} .
\]
Given $\alpha\in(0,1)$, we say that $f$ is \emph{locally H\"older for $d_\alpha$} if
$|f|_\alpha:=\sup_{n\in\N}\alpha^{-n}\var_n(f)$ is finite. Each $f\in\Lip(\Sigma,d_\alpha)$ has this property, as
$\var_n(f)\le\alpha^n|f|$, but a function which is locally H\"older for $d_\alpha$ need not be bounded, since there
is no restriction on $f(x)-f(y)$ if $x_1\ne y_1$.

\begin{theorem}\label{thm:unbounded}
Let $(\Sigma,\sigma)$ be a countable Markov shift with at least one periodic orbit, let $\alpha\in(0,1)$, and let
$f_0:\Sigma\to\mathbb R$ be bounded above, and locally H\"older for $d_\alpha$. Then there is a dense open set
$\mathcal U\subseteq\Lip(\Sigma,d_\alpha)$ such that, for each $\varphi\in\mathcal U$, the function $f_0+\varphi$ has
a unique maximizing measure, which is supported on a periodic orbit $\mathcal O_\varphi$. Moreover $\mathcal U$ can be
chosen so that the map $\varphi\mapsto\mathcal O_\varphi$ is locally constant, and so that for each
$\varphi\in\mathcal U$ there is $\gamma>0$ with
\begin{equation}\label{eq:locking}
\int(f_0+\varphi)\,d\nu\le\beta(f_0+\varphi)-\gamma\int d_\alpha(x,\mathcal O_\varphi)\,d\nu(x)
\qquad\text{for all }\nu\in\mathcal M(\Sigma,\sigma).
\end{equation}
\end{theorem}

Theorem~\ref{thm:main} is the case $f_0=0$. By the second part of Theorem~\ref{thm:unbounded}, the
maximizing measure for $f_0+\varphi$, where $\varphi\in\mathcal U$, does not change under small perturbations of
$\varphi$; this is known as \emph{locking} (see e.g.~\cite{BZ15}). This is a stronger property than uniqueness of the
maximizing measure. In fact, if $\Sigma$ is not compact, then the maximizing measures for functions close to a given
function $f$ need not be close, in the weak$^*$ topology, to the maximizing measure for $f$, even if the latter is unique.
For example, let $\Sigma=\N^{\N}$, and let $f(x):=0$ if $x_1=1$ and $f(x):=-1/x_1$ otherwise. Then the Dirac measure
at the fixed point $1^\infty$ is the unique maximizing measure for $f$, whereas if $n\ge2$, and $\one_{[n]}$ denotes
the indicator function of the set of those $x\in\Sigma$ with $x_1=n$, then the Dirac measure at $n^\infty$ is the
unique maximizing measure for $f+\frac2n\one_{[n]}$, although $\|\frac2n\one_{[n]}\|\to0$ as $n\to\infty$.

If only finitely many states occur in the points of $\Sigma$, then $\Sigma$ is a shift of finite type, and
Theorem~\ref{thm:main} is the theorem of Contreras \cite{Con16}. We prove Theorem~\ref{thm:unbounded} by reduction to
this case: we show that, for all $\varphi$ in some dense open subset of $\Lip(\Sigma,d_\alpha)$, the function
$f_0+\varphi$ has a maximizing measure, and all its maximizing measures are supported by a transitive shift of finite
type on finitely many states (see Lemma~\ref{lem:reduction}). Theorem~\ref{thm:unbounded} also holds for two-sided
countable Markov shifts (see Remark~\ref{rem:twosided}).

We now compare these results with those mentioned above. In \cite{BF14, BG10, JMU06} the existence of a maximizing
measure is obtained from conditions on the function near infinity. By Theorem~\ref{thm:unbounded}, no such condition is needed for typical functions; in particular, the set of those
functions in $\Lip(\Sigma,d_\alpha)$ which have a maximizing measure contains a dense open set. Garibaldi \& Gomes \cite{GG26} showed, for transitive $\Sigma$, that
if a locally H\"older function, bounded
above, has a maximizing measure with compact support, then it can be approximated by locally H\"older functions
which either do not have any maximizing measure, or have exactly one, supported on a periodic orbit; and that the
second alternative can be achieved if only finitely many periodic orbits of each period visit each state, or if the
function tends to $-\infty$ at infinity. 
Whether the second alternative can be achieved in general, and for an open set of functions, was left open (see
\cite[\S\S 1, 4]{GG26}). Theorem~\ref{thm:unbounded} shows that it can always be achieved, for a dense open set of
perturbations $\varphi$, without any of these conditions, and whether or not the given function has a maximizing measure
(see also Remark~\ref{rem:weaker-norm}).

Theorem~\ref{thm:main} applies to the full shift on $\N$, the symbolic model of
the Gauss map, but TPO does not hold for the Gauss map and H\"older functions on $[0,1]$ (see \cite{HJL25}); these
functions correspond to functions on $\N^{\N}$ which are Lipschitz for a metric whose completion is compact.
So for the full shift on $\N$, whether TPO holds depends on the metric. The proof of Lemma~\ref{lem:reduction} uses
the fact that $d_\alpha(x,y)=1$ whenever $x_1\ne y_1$, and a metric on $\N^{\N}$ whose completion is compact cannot
have a property of this kind.

\subsection*{Prevalence}
By Theorem~\ref{thm:main}, periodic optimization is typical in the topological sense. A measure-theoretic notion of
typicality is due to Hunt, Sauer \& Yorke \cite{HSY92}: a Borel subset $S$ of a Banach space $V$ is \emph{shy} if
there is a Borel probability measure $m$ on $V$, with compact support, such that $m(S+v)=0$ for all $v\in V$, and a
subset of $V$ is \emph{prevalent} if its complement is contained in a shy Borel set. For separable $V$, the shy sets are
the Haar null sets introduced earlier by Christensen \cite{Chr72} (see \cite{EN20, HSY93}). Hao, Koval \& Li \cite{HKL26}
showed that, for shifts of finite type on finite alphabets, the set of those Lipschitz functions which have a unique
maximizing measure, supported on a periodic orbit, is prevalent,
so that periodic optimization is typical in both senses (see \cite{BZ16, DLZ24, GSZ25} for earlier results on
prevalence in ergodic optimization, and \cite{JLLZ26, Mor21} for the uniqueness of the maximizing measure).
For countable Markov shifts, with the usual metric, this is true only in the case which is essentially that of a finite
alphabet:

\begin{theorem}\label{thm:prevalence}
Let $(\Sigma,\sigma)$ be a countable Markov shift with at least one periodic orbit, and let $\alpha\in(0,1)$.
\begin{enumerate}
\item[(a)] If only finitely many states occur in the periodic orbits of $\Sigma$, then the set of those
$f\in\Lip(\Sigma,d_\alpha)$ which have a unique maximizing measure, supported on a periodic orbit, is prevalent.
\item[(b)] If infinitely many states occur in the periodic orbits of $\Sigma$, then for every compact set
$\mathcal K\subseteq\Lip(\Sigma,d_\alpha)$ there is $f\in\Lip(\Sigma,d_\alpha)$ such that, for all $g\in\mathcal K$,
the function $f+g$ does not have any maximizing measure. In particular, the set of those functions in
$\Lip(\Sigma,d_\alpha)$ which have a maximizing measure is not prevalent.
\end{enumerate}
\end{theorem}

Part (b) applies whenever $\Sigma$ is transitive and infinitely many states occur in its points, for example if $\Sigma$
is the full shift on $\N$. In case (b) the set of functions in $\Lip(\Sigma,d_\alpha)$ which do not have any maximizing
measure is nowhere dense, by Theorem~\ref{thm:main}, but it contains a translate of every compact subset of
$\Lip(\Sigma,d_\alpha)$, which is a stronger property than not being contained in any shy Borel set
(cf.~\cite[Lem.~6.6.2]{EN20}). 
So for countable Markov shifts TPO does not imply that periodic optimization is prevalent.
To our knowledge, this is the first class of systems for which periodic optimization is known to be typical in one of
these two senses but not in the other.
For a continuous map of a compact metric space the opposite
implication holds: if the Lipschitz functions which have a maximizing measure supported on a periodic orbit form a
prevalent set, then this set is dense (see \cite{HSY92}), and so it contains a dense open set of functions with a
unique maximizing measure, supported on a periodic orbit (see \cite[Cor.~6.6]{HJXZ26}). 

Theorem~\ref{thm:prevalence} is proved in Section~\ref{sec:prevalence}, and also holds for two-sided countable Markov
shifts (see Remark~\ref{rem:twosided-prevalence}). For the full shift on $\N$, a function $f$ as in
(b) can be constructed as follows. For $g\in\mathcal K$ let $\lambda(g):=\limsup_{n\to\infty}g(n^\infty)$. As
$\mathcal K$ is compact, there are $\eta_n>0$ with $\eta_n\to0$ such that $g(n^\infty)<\lambda(g)+\eta_n$ for all
$n\in\N$ and $g\in\mathcal K$. Let $f(x):=-\eta_n$ if $x_1=x_2=n$, and $f(x):=-M$ if $x_1\ne x_2$, where $M$ is a
sufficiently large constant. Then, for all $g\in\mathcal K$, we have $\int(f+g)\,d\nu<\lambda(g)$ for every
$\nu\in\mathcal M(\Sigma,\sigma)$, but $\limsup_{n\to\infty}(f+g)(n^\infty)=\lambda(g)$, and so $f+g$ does not have any
maximizing measure. For general $\Sigma$ the definition of $\lambda(g)$ is similar, with the Dirac measures at the points
$n^\infty$ replaced by sequences of measures $\nu_k\in\mathcal M(\Sigma,\sigma)$ which, depending on $\Sigma$, are either
supported on periodic orbits of the same period, or satisfy $\nu_k(\{x\in\Sigma:x_1\in F\})\to0$ as $k\to\infty$ for
every finite set $F$ of states.

Theorem~\ref{thm:prevalence}(b) concerns bounded functions. By contrast, if $\Sigma$ is transitive, and $f_0$ is locally
H\"older for $d_\alpha$ and tends to $-\infty$ at infinity, then the set of those $\varphi\in\Lip(\Sigma,d_\alpha)$ for
which $f_0+\varphi$ has a unique maximizing measure, supported on a periodic orbit, is prevalent (see
Remark~\ref{rem:coercive}).

\subsection*{Acknowledgments} {W. Huang is partially supported by the National Key R\&D Program of China (Nos.~2024YFA1013602, 2024YFA1013600) and the National Natural Science Foundation of China grant (No.~12426201). L. Xu is partially supported by the National Key R\&D Program of China (Nos. 2024YFA1013602, 2024YFA1013600) and the National Natural Science Foundation (Nos.~12371197, 12426201). 
Y. Xu is supported by the Chinese Scholarship Council.
Y. Zhang is partially supported by the National Natural Science Foundation (No. 12671216), the Natural Science Foundation of Anhui Province (No.~2608085J001), the Startup Foundation
for Introducing Talent of Anhui University of Science and Technology (No.~YJ20240010), and the USTC-AUST Mathematics Basic Discipline Research Center.}

\section{Proof of Theorem~\ref{thm:unbounded}}

Let $(\Sigma,\sigma)$, $\alpha$ and $f_0$ be as in Theorem~\ref{thm:unbounded}. We work in the space
$\mathcal L:=\{f_0+\varphi:\varphi\in\Lip(\Sigma,d_\alpha)\}$, with the metric $(f,g)\mapsto\|f-g\|$; all
$f\in\mathcal L$ are locally H\"older for $d_\alpha$. As $f\in\mathcal L$ is bounded above, and $\Sigma$ has a
periodic orbit, then $\beta(f)$ is finite. Let $\bar f:=f-\beta(f)$, so that $\int\bar f\,d\nu\le0$ for all
$\nu\in\mathcal M(\Sigma,\sigma)$. We write
$S_nf:=\sum_{j=0}^{n-1}f\circ\sigma^j$, and $[w]:=\{x\in\Sigma:x_1\ldots x_m=w\}$ for a word $w=w_1\ldots w_m$ on
$\N$. If $V$ is a set of words of the same length, then set $[V]:=\bigcup_{w\in V}[w]$; in particular
$[A]=\{x\in\Sigma:x_1\in A\}$ for $A\subseteq\N$. Finally, let $\Sigma_A:=\Sigma\cap A^{\N}$, which is a shift of
finite type if $A$ is finite and $\Sigma_A\ne\emptyset$.

\begin{lemma}\label{lem:reduction}
Let $U$ be a non-empty open subset of $\mathcal L$. Then there are a non-empty open set $W\subseteq U$ and a finite
set $A\subseteq\N$ such that $\Sigma_A$ is a transitive shift of finite type, every $g\in W$ has a maximizing
measure, and every maximizing measure for $g$ is supported by $\Sigma_A$.
\end{lemma}

The proof is in two stages. We first find a function $f_2$ close to a given $f\in U$, a long word $w$ and a constant
$c>0$, such that $\nu([w])>c$ for all $\nu\in\mathcal M(\Sigma,\sigma)$ with $\int f_2\,d\nu\ge\beta(f_2)-c$. If
$x,\sigma^nx\in[w]$, then the orbit segment $x,\sigma x,\ldots,\sigma^{n-1}x$ is close to a periodic orbit, as $w$ is
long, and so $S_n\bar f_2(x)$ is bounded above by a small constant $\kappa$. We then add $\eps\one_{[A]}$ to $f_2$, where
$\eps$ is small but larger than $\kappa$, and $A$ is a finite set of states such that $\beta(f_2+\eps\one_{[A]})$ is
close to $\beta(f_2)+\eps$; note that $\|\eps\one_{[A]}\|\le2\eps$ for every $A\subseteq\N$. If $g$ is sufficiently close
to $f_2+\eps\one_{[A]}$, then $S_n\bar g(x)<0$ whenever $x,\sigma^nx\in[w]$ and $x_i\notin A$ for some
$i\in\{1,\ldots,n\}$. It follows that $g$ has a maximizing measure, and that every such measure is supported by
$\Sigma_A$.

\begin{proof}
Choose $f\in U$, and $\eps\in(0,1)$ such that $U$ contains the set $\mathcal B$ of all $g\in\mathcal L$ with
$\|g-f\|\le7\eps$. If $g\in\mathcal B$ then $|g|_\alpha\le|f|_\alpha+7$. Choose $m\in\N$ such that
$\kappa:=(|f|_\alpha+7)\,\alpha^{m+1}/(1-\alpha)\le\frac\eps8$.

\emph{Step 1: visits to a cylinder.} Let $w$ be a word of length $m$, and suppose that $x\in[w]$ and
$\sigma^nx\in[w]$, where $n\in\N$. Then $x_{i+n}=x_i$ for $1\le i\le m$. In particular $x_{n+1}=x_1$, so the
periodic point $p:=(x_1\ldots x_n)^\infty$ belongs to $\Sigma$, and by iterating the identity $x_{i+n}=x_i$ we see
that $p$ agrees with $x$ in the first $n+m$ coordinates. If
$g\in\mathcal B$, then $|S_ng(x)-S_ng(p)|\le\sum_{j=0}^{n-1}\var_{n+m-j}(g)\le\kappa$, and so
\begin{equation}\label{eq:closing}
S_n\bar g(x)\le S_n\bar g(p)+\kappa=n\int\bar g\,d\mu_p+\kappa\le\kappa,\qquad\text{where }
\mu_p:=\frac1n\sum_{j=0}^{n-1}\delta_{\sigma^jp}\in\mathcal M(\Sigma,\sigma).
\end{equation}

\emph{Step 2: the choice of $w$.} Let $t:=\eps\alpha^m$. If $V$ is a set of words of length $m$, then
$d_\alpha(x,y)\ge\alpha^{m-1}$ whenever exactly one of $x,y$ belongs to $[V]$, so
$\|t\one_{[V]}\|\le t(1+\alpha^{1-m})\le2\eps$. Choose $\mu_1\in\mathcal M(\Sigma,\sigma)$ with
$\int f\,d\mu_1>\beta(f)-\frac t4$, then a finite set $V$ of words of length $m$ with $\mu_1([V])>\frac34$, and let
$f_1:=f+t\one_{[V]}$. Then
\[
\beta(f_1)\ge\int f_1\,d\mu_1>\beta(f)+\frac t2,\qquad\text{whereas}\qquad
\int f_1\,d\nu\le\beta(f)+\frac t4\quad\text{if }\nu([V])\le\frac14 .
\]
So if $\nu\in\mathcal M(\Sigma,\sigma)$ and $\int f_1\,d\nu\ge\beta(f_1)-\frac t4$, then $\nu([V])>\frac14$. Let
$c:=t/(16\,\#V)$, where $\#V$ denotes the cardinality of $V$, and choose $\mu_2\in\mathcal M(\Sigma,\sigma)$ with
$\int f_1\,d\mu_2>\beta(f_1)-2c$. As $2c<\frac t4$, we have $\mu_2([V])>\frac14$, and so there is a word $w\in V$
with $\mu_2([w])>1/(4\,\#V)=4c/t$. We fix this word $w$, and let $f_2:=f_1+t\one_{[w]}$. Then
\[
\beta(f_2)\ge\int f_2\,d\mu_2>\beta(f_1)+2c,\qquad\text{whereas}\qquad
\int f_2\,d\nu\le\beta(f_1)+c\quad\text{if }\nu([w])\le c,
\]
since $t<1$. In other words,
\begin{equation}\label{eq:gap2}
\int\bar f_2\,d\nu<-c\qquad\text{for all }\nu\in\mathcal M(\Sigma,\sigma)\text{ with }\nu([w])\le c .
\end{equation}

\emph{Step 3: the choice of $A$ and $W$.} Fix $L\in\N$ with $L\ge4/c$, and let $\delta:=\eps/(32L)$, so that
$4\delta\le\frac c2$. Choose $\mu_3\in\mathcal M(\Sigma,\sigma)$ with $\int f_2\,d\mu_3>\beta(f_2)-\delta$, then a finite
set $A\subseteq\N$ with $\eps\,\mu_3(\Sigma\setminus[A])<\delta$, and let $f_3:=f_2+\eps\one_{[A]}$. Let $W$ be the
open ball of radius $\delta$ about $f_3$ in $\mathcal L$. As $\|\eps\one_{[A]}\|\le2\eps$, we have $\|g-f\|\le7\eps$
for all $g\in W$, and so $W\subseteq\mathcal B\subseteq U$. As
$\beta(f_3)\ge\int f_3\,d\mu_3>\beta(f_2)+\eps-2\delta$, and $\bar g\le\bar f_3+2\delta$ for all $g\in W$, we have
\begin{equation}\label{eq:compare}
\bar g\le\bar f_2-\eps\one_{\Sigma\setminus[A]}+4\delta\qquad\text{for all }g\in W .
\end{equation}
By \eqref{eq:gap2} it follows that
\begin{equation}\label{eq:gap}
\int\bar g\,d\nu\le-\frac c2\qquad\text{for all }g\in W\text{ and all }\nu\in\mathcal M(\Sigma,\sigma)
\text{ with }\nu([w])\le c .
\end{equation}

\emph{Step 4: orbit segments between consecutive visits to $[w]$.} Let $g\in W$, and suppose that $x\in[w]$ and
$\sigma^nx\in[w]$, where $n\in\N$, and that $\sigma^jx\notin[w]$ for $0<j<n$. We say that the orbit segment
$x,\sigma x,\ldots,\sigma^{n-1}x$ is \emph{exceptional} if $n>L$, or if $x_i\notin A$ for some
$i\in\{1,\ldots,n\}$. We claim that if it is exceptional then
\begin{equation}\label{eq:exceptional}
S_n\bar g(x)\le-\frac\eps2-\frac c4\,S_n\one_{\Sigma\setminus[A]}(x).
\end{equation}

Suppose first that $n\le L$. Then $x_i\notin A$ for some $i\in\{1,\ldots,n\}$, so
$b:=S_n\one_{\Sigma\setminus[A]}(x)\ge1$. By \eqref{eq:compare}, and \eqref{eq:closing} for the function $f_2$,
\[
S_n\bar g(x)\le S_n\bar f_2(x)-\eps b+4\delta n\le\kappa-\eps b+4\delta L\le\frac\eps4-\eps b
\le-\frac\eps2-\frac\eps4\,b,
\]
as $\kappa\le\frac\eps8$, $4\delta L=\frac\eps8$ and $b\ge1$. This implies \eqref{eq:exceptional}, since $c\le\eps$.

Now suppose that $n>L$. The point $p$ of Step~1 agrees with $x$ in the first $n+m$ coordinates, so
$\sigma^jp\notin[w]$ for $0<j<n$. Hence $\mu_p([w])=\frac1n<c$, and \eqref{eq:closing} and \eqref{eq:gap} give
$S_n\bar g(x)\le-\frac c2n+\kappa$. As $\frac c4n>1>\frac\eps2+\kappa$, and
$S_n\one_{\Sigma\setminus[A]}(x)\le n$, this again implies \eqref{eq:exceptional}.

\emph{Step 5: visits to states outside $A$.} We now show that
\begin{equation}\label{eq:localization}
\int\bar g\,d\nu\le-\frac c4\,\nu(\Sigma\setminus[A])\qquad\text{for all }g\in W\text{ and all }
\nu\in\mathcal M(\Sigma,\sigma).
\end{equation}
As $\bar g$ is bounded above, the ergodic decomposition and the ergodic theorem may be applied to it, even if
$\int\bar g\,d\nu=-\infty$. So we may assume that $\nu$ is ergodic, and by \eqref{eq:gap} that $\nu([w])>0$, and there
is $x\in[w]$, with $\sigma^Nx\in[w]$ for infinitely many $N\in\N$, such that
$\frac1NS_N\bar g(x)\to\int\bar g\,d\nu$ (possibly $-\infty$) and
$\frac1NS_N\one_{\Sigma\setminus[A]}(x)\to\nu(\Sigma\setminus[A])$ as $N\to\infty$. For each $N$ with
$\sigma^Nx\in[w]$, the visits to $[w]$ divide the orbit segment $x,\sigma x,\ldots,\sigma^{N-1}x$ into consecutive
pieces of the kind considered in Step~4. If $k$ of these are exceptional, then the others form at most $k+1$ runs of
consecutive pieces, and $\one_{\Sigma\setminus[A]}$ vanishes along each run. As each run begins and ends with a visit
to $[w]$, we may apply \eqref{eq:closing} to the run as a whole, so that the error $\kappa$ occurs only once for each
run. Applying \eqref{eq:exceptional} to each exceptional piece, we obtain
\[
S_N\bar g(x)\le(k+1)\kappa-\frac\eps2\,k-\frac c4\,S_N\one_{\Sigma\setminus[A]}(x)
\le\kappa-\frac c4\,S_N\one_{\Sigma\setminus[A]}(x).
\]
Dividing by $N$, and letting $N\to\infty$, we obtain \eqref{eq:localization}.

\emph{Step 6: maximizing measures.} Let $g\in W$, and choose $\nu_j\in\mathcal M(\Sigma,\sigma)$ with
$\int g\,d\nu_j\to\beta(g)$ as $j\to\infty$. By \eqref{eq:localization} and invariance,
$\nu_j(\{x\in\Sigma:x_i\notin A\})=\nu_j(\Sigma\setminus[A])\to0$ as $j\to\infty$, for all $i\in\N$. So for each
$\eta>0$ there are finite sets $A_i\supseteq A$ such that $\nu_j(\{x\in\Sigma:x_i\notin A_i\})\le2^{-i}\eta$ for all
$i,j\in\N$. As $\Sigma$ is closed in $\N^{\N}$, the set $\{x\in\Sigma:x_i\in A_i\text{ for all }i\in\N\}$ is compact,
and its complement has measure at most $\eta$ with respect to every $\nu_j$. So by Prohorov's theorem (see
\cite[Thm.~5.1]{Bil99}) we may assume, after passing to a subsequence, that $(\nu_j)$ converges weakly to a Borel
probability measure $\nu$ on $\Sigma$. 
Since $\sigma$ is continuous, $\nu\in\mathcal M(\Sigma,\sigma)$. For each $i\in\N$ the set $\{x\in\Sigma:x_i\notin A\}$ is
open, and its measure with respect to $\nu_j$ tends to $0$ as $j\to\infty$, so it has $\nu$-measure $0$; hence
$\nu(\Sigma_A)=1$. As $g$ is continuous and bounded above,
$\beta(g)=\lim_{j\to\infty}\int g\,d\nu_j\le\int g\,d\nu$, so $\nu$ is a maximizing measure for $g$. Conversely, if
$\nu$ is any maximizing measure for $g$, then $\nu([A])=1$ by \eqref{eq:localization}, and hence $\nu(\Sigma_A)=1$ by
invariance.

It remains to ensure that the shift of finite type is transitive. Let $A'$ be the set of states which occur in
those points of $\Sigma_A$ that begin with $w_1$ and have infinitely many coordinates equal to $w_1$; this set does
not depend on $g$. If $\nu$ is an ergodic maximizing measure for $g\in W$, then $\nu([w])>0$ by \eqref{eq:gap}, so
$\nu$-almost every point of $[w]$ visits $[w]$ infinitely often, and therefore belongs to $\Sigma_{A'}$. In
particular $A'\ne\emptyset$, and as $\sigma(\Sigma_{A'})\subseteq\Sigma_{A'}$, it follows by ergodicity that
$\nu(\Sigma_{A'})=1$. By ergodic decomposition this holds for every maximizing measure for $g$. Finally, for all
$a,b\in A'$, some point of $\Sigma_{A'}$ begins with $a$ and has a later coordinate equal to $b$, so $\Sigma_{A'}$ is
transitive, and the lemma holds with $A'$ in place of $A$.
\end{proof}

\begin{proof}[Proof of Theorem~\ref{thm:unbounded}]
Let $U$ be a non-empty open subset of $\mathcal L$, and let $W$ and $A$ be as in Lemma~\ref{lem:reduction}. As $A$ is
finite, $g|_{\Sigma_A}\in\Lip(\Sigma_A,d_\alpha)$ for all $g\in\mathcal L$. The restriction map
$\Lip(\Sigma,d_\alpha)\to\Lip(\Sigma_A,d_\alpha)$ is linear and bounded, and is surjective by McShane's extension
theorem \cite{Mc34}, so it is open, by the open mapping theorem; hence so is the map $g\mapsto g|_{\Sigma_A}$ from
$\mathcal L$ to $\Lip(\Sigma_A,d_\alpha)$. 
By Contreras' theorem \cite{Con16} (see also \cite[Lem.~9.4]{HJXZ26}) there is a dense open set
$\mathcal V\subseteq\Lip(\Sigma_A,d_\alpha)$ such that each function in $\mathcal V$ has a maximizing measure in
$\mathcal M(\Sigma_A,\sigma)$ which is supported on a periodic orbit. As the map $g\mapsto g|_{\Sigma_A}$ is continuous and
open, the set $W':=\{g\in W:g|_{\Sigma_A}\in\mathcal V\}$ is open and non-empty. If $g\in W'$ then, by
Lemma~\ref{lem:reduction}, each maximizing measure for $g|_{\Sigma_A}$ is also a maximizing measure for $g$. So each
$g\in W'$ has a maximizing measure which is supported on a periodic orbit.

For each periodic orbit $\mathcal O\subseteq\Sigma$, let $\mu_{\mathcal O}$ be the invariant probability measure
supported on $\mathcal O$, and let $\mathcal L_{\mathcal O}:=\{f\in\mathcal L:\int f\,d\mu_{\mathcal O}=\beta(f)\}$,
which is closed, since $f\mapsto\int f\,d\mu_{\mathcal O}$ and $f\mapsto\beta(f)$ are continuous on $\mathcal L$. There
are only countably many periodic orbits, and the sets $\mathcal L_{\mathcal O}$ cover $W'$. As $\mathcal L$ is a complete
metric space, the Baire category theorem implies that, for some $\mathcal O$, the interior
$\operatorname{int}(\mathcal L_{\mathcal O})$ intersects $W'$, and hence $U$. As $U$ was arbitrary, the union of the sets
$\operatorname{int}(\mathcal L_{\mathcal O})$ is dense and open in $\mathcal L$, and so
$\mathcal U:=\{\varphi\in\Lip(\Sigma,d_\alpha):f_0+\varphi\in\operatorname{int}(\mathcal L_{\mathcal O})\text{ for some }
\mathcal O\}$ is dense and open in $\Lip(\Sigma,d_\alpha)$.

Now let $f\in\operatorname{int}(\mathcal L_{\mathcal O})$. The function $x\mapsto d_\alpha(x,\mathcal O)$ belongs to
$\Lip(\Sigma,d_\alpha)$, and vanishes on $\mathcal O$. So if $\gamma>0$ is sufficiently small then
$f+\gamma d_\alpha(\cdot,\mathcal O)\in\mathcal L_{\mathcal O}$, and hence
\[
\int f\,d\nu+\gamma\int d_\alpha(x,\mathcal O)\,d\nu(x)\le\beta(f+\gamma d_\alpha(\cdot,\mathcal O))
=\int f\,d\mu_{\mathcal O}=\beta(f)\qquad\text{for all }\nu\in\mathcal M(\Sigma,\sigma).
\]
This proves \eqref{eq:locking}. It also shows that if $\nu$ is a maximizing measure for $f$ then $\nu(\mathcal O)=1$, and
so $\nu=\mu_{\mathcal O}$. So $\mu_{\mathcal O}$ is the unique maximizing measure for every $f$ in
the open set $\operatorname{int}(\mathcal L_{\mathcal O})$, and in particular the map
$\varphi\mapsto\mathcal O_\varphi$ is locally constant.
\end{proof}

\begin{remark}\label{rem:weaker-norm}
If $\varphi\in\mathcal U$, then the maximizing measure for $f_0+\varphi$ does not change under perturbations which are small
in the weaker norm $\|h\|_{\mathrm{sv}}:=\|h\|_\infty+\sum_{i=1}^\infty\var_i(h)$ used in \cite{GG26}.
Moreover the set $\mathcal U$ defined in the proof of Theorem~\ref{thm:unbounded} is dense and open for this norm as
well, which answers a question left open in \cite[\S 4]{GG26}. Indeed, let $\mathcal O:=\mathcal O_\varphi$ have $p$ points, and let $\mu$ be the maximizing measure for
$f_0+\varphi$. Choose $N\in\N$ such that any two points of $\mathcal O$ differ in one
of their first $N-1$ coordinates, and let $V$ be the set of those $x\in\Sigma$ whose first $N$ coordinates are those of
some point of $\mathcal O$. If $x,\sigma x,\ldots,\sigma^{n-1}x\in V$, then there is $y\in\mathcal O$ such that
$\sigma^ix$ and $\sigma^iy$ have the same first $n-i$ coordinates for $0\le i<n$, and so
\[
S_nh(x)\le S_nh(y)+\sum_{i=1}^n\var_i(h)\le n\int h\,d\mu+(2p+1)\|h\|_{\mathrm{sv}} .
\]
If $\nu\in\mathcal M(\Sigma,\sigma)$ is ergodic, and $\nu\ne\mu$, then the orbit of $\nu$-almost every point leaves $V$
infinitely often, and $d_\alpha(x,\mathcal O)\ge\alpha^{N-1}$ if $x\notin V$, so the ergodic theorem gives
\[
\int h\,d\nu-\int h\,d\mu\le(2p+3)\|h\|_{\mathrm{sv}}\,\nu(\Sigma\setminus V)
\le(2p+3)\alpha^{1-N}\|h\|_{\mathrm{sv}}\int d_\alpha(x,\mathcal O)\,d\nu(x) .
\]
By \eqref{eq:locking}, if $(2p+3)\alpha^{1-N}\|h\|_{\mathrm{sv}}<\gamma$, then $\mu$ is the unique maximizing measure for
$f_0+\varphi+h$.
Now $\|h\|_{\mathrm{sv}}\le\|h\|/(1-\alpha)$ for all $h\in\Lip(\Sigma,d_\alpha)$. So a dense subset of
$\Lip(\Sigma,d_\alpha)$ is also dense for the norm $\|\cdot\|_{\mathrm{sv}}$; and if $h\in\Lip(\Sigma,d_\alpha)$
satisfies the above inequality, then so does every function in $\Lip(\Sigma,d_\alpha)$ which is sufficiently close to
$h$, so that $f_0+\varphi+h\in\operatorname{int}(\mathcal L_{\mathcal O})$, and hence $\varphi+h\in\mathcal U$.
\end{remark}

\begin{remark}\label{rem:twosided}
Theorem~\ref{thm:unbounded} also holds for two-sided countable Markov shifts $\Sigma\subseteq\N^{\mathbb Z}$, with the
metric $(x,y)\mapsto\alpha^{\min\{|i|:x_i\ne y_i\}}$, and with $\var_n(f)$ defined using the coordinates $x_i$ with
$|i|<n$. The proof requires only the following changes. The word $w$ is given by the coordinates from $-m$ to $m$, so
that the point $p$ in Step~1 agrees with $x$ in the coordinates from $-m$ to $n+m$, and $\kappa$ is replaced by
$2\kappa$. In Step~6, $A'$ is the set of states which occur in those points of $\Sigma_A$ in which $w_0$ occurs
infinitely often in both directions. Finally, Contreras' theorem is replaced by typical periodic optimization for
two-sided shifts of finite type, which follows from \cite{HLMXZ25}.
\end{remark}

\section{Proof of Theorem~\ref{thm:prevalence}}\label{sec:prevalence}

\subsection*{Finitely many states}
To prove (a), let $A$ be the finite set of states which occur in the periodic orbits of $\Sigma$. If
$\nu\in\mathcal M(\Sigma,\sigma)$ then, by the Poincar\'e recurrence theorem, $\nu$-almost every $x\in\Sigma$ satisfies
$x_{n+1}=x_1$ for some $n\in\N$, so that $x_1\in A$; by invariance, $\nu(\Sigma_A)=1$. So the maximizing measures for
$f\in\Lip(\Sigma,d_\alpha)$ are those for the restriction $f|_{\Sigma_A}$, and it suffices to show that the set of
those $f\in\Lip(\Sigma,d_\alpha)$ such that $f|_{\Sigma_A}$ has a unique maximizing measure, supported on a periodic
orbit, is prevalent. Each state in $A$ is preceded by a state in $A$ in some periodic orbit, so
$\sigma(\Sigma_A)=\Sigma_A$, and we may apply \cite[Thm.~1.1]{HKL26} to $\Sigma_A$. So there are a Borel set
$S\subseteq\Lip(\Sigma_A,d_\alpha)$ which contains all $g\in\Lip(\Sigma_A,d_\alpha)$ without this property, and a compactly supported Borel probability measure
$m$ on $\Lip(\Sigma_A,d_\alpha)$ with $m(S+v)=0$ for all $v\in\Lip(\Sigma_A,d_\alpha)$.

We first define a map $R:\Sigma\to\Sigma_A$. For each $a\in A$, choose a point $y^a\in\Sigma_A$ which begins with $a$,
and choose a point $y\in\Sigma_A$. For $x\in\Sigma$, let $n(x)$ be the supremum of those $n\ge0$ such that
$x_1,\ldots,x_n\in A$. Let $R(x):=x$ if $n(x)=\infty$; let $R(x):=y$ if $n(x)=0$; and if $1\le n(x)<\infty$, let $R(x)$
be the point of $\Sigma_A$ which begins with $x_1\ldots x_{n(x)}$ and satisfies $\sigma^{n(x)-1}R(x)=y^a$, where
$a:=x_{n(x)}$. Suppose that $x,x'\in\Sigma$ first differ in the $i$-th coordinate. If $n(x)<i-1$ or $n(x')<i-1$, then
$n(x)=n(x')$ and $R(x)=R(x')$; otherwise $R(x)$ and $R(x')$ have the same first $i-1$ coordinates. So
$d_\alpha(R(x),R(x'))\le d_\alpha(x,x')$ for all $x,x'\in\Sigma$, and $g\mapsto g\circ R$ is a bounded linear map from
$\Lip(\Sigma_A,d_\alpha)$ to $\Lip(\Sigma,d_\alpha)$. Let $m'$ be the image of $m$ under this map, and let $S'$ be the
Borel set of those $f\in\Lip(\Sigma,d_\alpha)$ with $f|_{\Sigma_A}\in S$. As $(g\circ R)|_{\Sigma_A}=g$ for all
$g\in\Lip(\Sigma_A,d_\alpha)$, we have $m'(S'+v)=m(S+v|_{\Sigma_A})=0$ for all $v\in\Lip(\Sigma,d_\alpha)$. So $S'$ is
shy, which proves (a).

\subsection*{Infinitely many states}
We now prove (b). Let $\mathcal K\subseteq\Lip(\Sigma,d_\alpha)$ be compact, and choose $D\ge1$ such that $\|g\|\le D$
for all $g\in\mathcal K$. 
We shall find $f\in\Lip(\Sigma,d_\alpha)$ such that for each $g\in\mathcal K$ there exists
$\lambda(g)\in[-D,D]$ with
\begin{equation}\label{eq:notattained}
\beta(f+g)\ge\lambda(g),\qquad\text{but}\qquad\int(f+g)\,d\nu<\lambda(g)\quad\text{for all ergodic }
\nu\in\mathcal M(\Sigma,\sigma).
\end{equation}
By ergodic decomposition, $f+g$ then does not have any maximizing measure.
This implies the
final statement in (b): if a Borel set $S$ contains all functions which do not have any maximizing measure, and $m$ is a
Borel probability measure whose support is equal to $\mathcal K$, then $f+\mathcal K\subseteq S$, so $m(S-f)=1$, and
hence $S$ is not shy.

We shall use the following consequence of the compactness of $\mathcal K$. For $k\in\N$ let
$\lambda_k:\mathcal K\to[-D,D]$ be such that $|\lambda_k(g)-\lambda_k(g')|\le\|g-g'\|_\infty$ for all
$g,g'\in\mathcal K$, and let $\lambda(g):=\limsup_{k\to\infty}\lambda_k(g)$. Then
$\max\{0,\sup_{g\in\mathcal K}(\lambda_k(g)-\lambda(g))\}\to0$ as $k\to\infty$, as can be seen by covering $\mathcal K$ by
finitely many balls of small radius. In the cases below, $\lambda_k(g)$ will be the integral of $g$ with respect to an
invariant measure, or the supremum of such integrals over a set of invariant measures, so this condition on $\lambda_k$ is
satisfied.

We say that two states belong to the same \emph{class} if some periodic orbit visits both of them; this defines an
equivalence relation on the set of those states which occur in periodic orbits. For a class $C$ let $\mathcal M_C$ be the set of
$\nu\in\mathcal M(\Sigma,\sigma)$ with $\nu(\Sigma_C)=1$. If $\nu\in\mathcal M(\Sigma,\sigma)$ is ergodic, then
$\nu$-almost every point visits each state $a$ with $\nu([a])>0$ infinitely often, so all such states belong to a
single class $C$, and $\nu\in\mathcal M_C$. We distinguish three cases.

\emph{Case 1: there are infinitely many classes $C_1,C_2,\ldots$.} For $g\in\mathcal K$ let
$\beta_k(g):=\sup\{\int g\,d\nu:\nu\in\mathcal M_{C_k}\}$ and $\lambda(g):=\limsup_{k\to\infty}\beta_k(g)$. Then
$\eta_k:=\max\{0,\sup_{g\in\mathcal K}(\beta_k(g)-\lambda(g))\}\to0$ as $k\to\infty$. Let $f(x):=-\eta_k-\frac1k$ if
$x_1\in C_k$, and $f(x):=0$ if $x_1$ does not occur in any periodic orbit;
then $f\in\Lip(\Sigma,d_\alpha)$, as $f$ is bounded and depends only on $x_1$.
If $g\in\mathcal K$ and
$\nu\in\mathcal M_{C_k}$, then $\int(f+g)\,d\nu\le\beta_k(g)-\eta_k-\frac1k<\lambda(g)$, and
$\beta(f+g)\ge\limsup_{k\to\infty}(\beta_k(g)-\eta_k-\frac1k)=\lambda(g)$. This proves \eqref{eq:notattained}.

In the remaining cases there is an infinite class $C$. A \emph{return word} to a state $a\in C$ is a word
$w=w_1\ldots w_\ell$ such that $w_1=a$, $w_i\ne a$ for $1<i\le\ell$, and the periodic point $w^\infty:=ww\cdots$ belongs
to $\Sigma$; all its symbols then belong to $C$.

\emph{Case 2: for some $a\in C$ and $\ell\in\N$ there are infinitely many return words $w^1,w^2,\ldots$ to $a$ of
length $\ell$.} Let $\mathcal O_k$ be the orbit of $(w^k)^\infty$, let $\mu_k$ be the invariant probability measure
supported on $\mathcal O_k$, and let $Z_k$ be the set of those $x\in\Sigma$ whose first $2\ell$ coordinates are the same
as those of some point of $\mathcal O_k$. Exactly one of the first $\ell$ coordinates of such a point $x$ is equal to
$a$, and the $\ell$ coordinates beginning with this one form the word $w^k$. So the sets $Z_k$ are pairwise disjoint.
For $g\in\mathcal K$ let $\lambda(g):=\limsup_{k\to\infty}\int g\,d\mu_k$. Then
$\eta_k:=\max\{0,\sup_{g\in\mathcal K}(\int g\,d\mu_k-\lambda(g))\}\to0$ as $k\to\infty$. Let
$$M:=(2\ell+2)D+\frac D{1-\alpha}+1,\qquad f(x):=\begin{cases}-\eta_k-\frac1k&\text{if }x\in Z_k,\ k\in\N,\\
-M&\text{if }x\notin Z:=\bigcup_{k\in\N}Z_k.\end{cases}$$
As $f$ is bounded, and depends only on the first $2\ell$ coordinates, $f\in\Lip(\Sigma,d_\alpha)$.

Let $g\in\mathcal K$. As $f=-\eta_k-\frac1k$ on $\mathcal O_k$, we have $\int(f+g)\,d\mu_k\le\lambda(g)-\frac1k$ for all
$k\in\N$, and $\beta(f+g)\ge\limsup_{k\to\infty}\int(f+g)\,d\mu_k=\lambda(g)$. Now let $\nu$ be an ergodic invariant
measure other than the measures $\mu_k$. If $\sigma^jx\in Z_k$ and $\sigma^{j+1}x\in Z_{k'}$, then $w^k$ and $w^{k'}$
both occur in the word $x_{j+2}\ldots x_{j+2\ell}$, beginning at the first occurrence of $a$ in it, and so $k=k'$. It
follows that if $\sigma^jx\in Z$ for $s\le j<s+n$, where $s\ge0$ and $n\ge1$, then for some $k\in\N$ and some
$y\in\mathcal O_k$ the points $\sigma^sx$ and $y$ have the same first $n+2\ell-1$ coordinates. In particular, if
$\sigma^jx\in Z$ for all $j\ge s$ then $\sigma^sx\in\mathcal O_k$. As $\nu(\mathcal O_k)=0$ for all $k$, we see that
$\nu$-almost every $x$ has $\sigma^jx\notin Z$ for infinitely many $j$, and so $q:=\nu(\Sigma\setminus Z)>0$.
Moreover, for $s$, $n$, $k$ and $y$ as above,
$$\sum_{j=s}^{s+n-1}g(\sigma^jx)\le\sum_{i=0}^{n-1}\bigl(g(\sigma^iy)+D\alpha^{n-i}\bigr)
\le n\int g\,d\mu_k+2\ell D+\frac D{1-\alpha},$$
as the sum of $g-\int g\,d\mu_k$ over $\ell$ consecutive points of the orbit $\mathcal O_k$ is $0$. 
As $\int g\,d\mu_k-\eta_k\le\lambda(g)$, it follows that
$S_n(f+g)(\sigma^sx)\le n\lambda(g)+2\ell D+D/(1-\alpha)$, whereas
$(f+g)(\sigma^jx)\le D-M\le\lambda(g)+2D-M$ if $\sigma^jx\notin Z$. So if we divide $\{0,1,2,\ldots\}$ into blocks of
consecutive integers, each of which ends at a time $j$ with $\sigma^jx\notin Z$ and does not contain any other such time,
then, by the choice of $M$,
\[
\sum_{j\in J}(f+g)(\sigma^jx)\le(\#J)\,\lambda(g)-1\qquad\text{for each block }J,
\]
where $\#J$ denotes the cardinality of $J$.
 The frequency of the times at which blocks end is $q$, for $\nu$-almost every $x$, so by the
ergodic theorem $\int(f+g)\,d\nu\le\lambda(g)-q<\lambda(g)$. This proves \eqref{eq:notattained}.

\emph{Case 3: for all $a\in C$ and $\ell\in\N$ there are only finitely many return words to $a$ of length $\ell$.} We
first note that, for each finite set $F\subseteq C$ and each $\ell\in\N$,
\begin{equation}\label{eq:finitelymany}
\text{only finitely many words of length at most }\ell\text{ in }\Sigma_C\text{ begin and end with elements of }F,
\end{equation}
where a word in $\Sigma_C$ is one which occurs in some point of $\Sigma_C$. Indeed, a word in $\Sigma_C$ which begins
and ends with $p\in F$ is a concatenation of return words to $p$, followed by $p$, so there are only finitely many such
words of each length. If $p,q\in F$, and $v$ is a word such that $qvp$ is a word in $\Sigma_C$, then $u\mapsto uvp$ is an
injective map from the words which begin with $p$ and end with $q$ to the words which begin and end with $p$, so
\eqref{eq:finitelymany} follows. For $N\in\N$ let $F_N:=C\cap\{1,\ldots,N\}$. We only consider $N$ large enough that
$F_N\ne\emptyset$.

\emph{Step 1.} We claim that some $\nu\in\mathcal M_C$ satisfies $\nu([F_N])\le\frac1N$. Each $b\in C\setminus F_N$
occurs in some word $prq$ in $\Sigma_C$ with $p,q\in F_N$, where $r$ is a word on $C\setminus F_N$. As $C\setminus F_N$
is infinite, there are infinitely many such words, so by \eqref{eq:finitelymany} their lengths are unbounded. As
$F_N$ is finite, there are $p,q\in F_N$ for which the length of $r$ can be chosen arbitrarily large. Fix a word $v$ such
that $qvp$ is a word in $\Sigma_C$. If $r$ is sufficiently long then the invariant measure supported on the orbit of
$(prqv)^\infty$ has the required property, since all symbols of $r$ belong to $C\setminus F_N$.

For $g\in\mathcal K$, let $\lambda_N(g):=\sup\{\int g\,d\nu:\nu\in\mathcal M_C,\ \nu([F_N])\le\frac1N\}$.
The map $N\mapsto\lambda_N(g)$ is non-increasing;
let $\lambda(g):=\lim_{N\to\infty}\lambda_N(g)$. (For the transitive countable Markov shift
$\Sigma_C$ this is the value denoted by $\beta_\infty(g)$ in \cite{Vel26}.) As $\mathcal K$ is compact, the
convergence is uniform on $\mathcal K$.

\emph{Step 2.} Let $\eps\in(0,2D]$, and let $\zeta:C\to[0,4D]$ be such that
$\int(g-\zeta(x_1))\,d\nu\le\lambda(g)+\eps$ for all $g\in\mathcal K$ and $\nu\in\mathcal M_C$. We claim that there is
$N\in\N$ such that
\begin{equation}\label{eq:improve}
\int(g-\zeta(x_1))\,d\nu\le\lambda(g)+\frac\eps2+\eps\,\nu([F_N])\qquad\text{for all }g\in\mathcal K\text{ and all }
\nu\in\mathcal M_C .
\end{equation}

Choose $K\in\N$ such that $\lambda_K(g)\le\lambda(g)+\frac\eps8$ for all $g\in\mathcal K$. For $p,q\in F_K$, choose a
word $v^{q,p}$, possibly empty, such that $qv^{q,p}p$ is a word in $\Sigma_C$, and let $c$ be the maximum of the lengths
of these words. Let $g\in\mathcal K$, and let $h(x):=g(x)-\zeta(x_1)-\lambda(g)$ for $x\in\Sigma_C$, so that $\|h\|_\infty\le6D$,
and $h$ is Lipschitz with constant $5D$. Suppose that $x\in\Sigma_C$ and $n\in\N$ are such that $x_1,x_{n+1}\in F_K$.
Let $v:=v^{q,p}$ with $q:=x_{n+1}$ and $p:=x_1$, and let $\mu$ be the invariant measure supported on the orbit of
$z:=(x_1\ldots x_{n+1}v)^\infty$. As $x$ and $z$ have the same first $n+1$ coordinates, and $z$ has period
$n+1+|v|$, where $|v|\le c$ is the length of $v$, we have
\begin{equation}\label{eq:close}
S_nh(x)\le S_nh(z)+\frac{5D}{1-\alpha}\le(n+1+|v|)\int h\,d\mu+6D(1+c)+\frac{5D}{1-\alpha}\le n\tau+C_1
\end{equation}
whenever $\tau\in[0,2D]$ and $\int h\,d\mu\le\tau$, where $C_1:=8D(1+c)+5D/(1-\alpha)$. By assumption we may always take
$\tau=\eps$. If $x_2,\ldots,x_n\notin F_K$ and $n\ge K(c+2)$ then $\mu([F_K])\le\frac{c+2}n\le\frac1K$, so that
$\int h\,d\mu\le\int g\,d\mu-\lambda(g)\le\frac\eps8$, and we may take $\tau=\frac\eps8$.

Now let $\ell\in\N$ satisfy $\ell\ge K(c+2)$ and $\ell\ge16C_1/\eps$. By \eqref{eq:finitelymany} there is $N\ge K$ such
that all symbols of all words of length at most $\ell+1$ in $\Sigma_C$ which begin and end with elements of $F_K$ belong
to $F_N$. In order to prove \eqref{eq:improve} we may assume that $\nu$ is ergodic. If $\nu([F_K])=0$ then
$\int h\,d\nu\le\int g\,d\nu-\lambda(g)\le\frac\eps8$. Otherwise, by the ergodic theorem there is $x\in\Sigma_C$ which
visits $[F_K]$ infinitely often, with $x_1\in F_K$, such that $\frac1TS_Th(x)\to\int h\,d\nu$ and
$\frac1TS_T\one_{[F_N]}(x)\to\nu([F_N])$ as $T\to\infty$. For each $T\in\N$ with $x_{T+1}\in F_K$, the visits to $[F_K]$
divide the orbit segment $x,\sigma x,\ldots,\sigma^{T-1}x$ into consecutive pieces. We say that a piece is \emph{long}
if it consists of more than $\ell$ points, and \emph{short} otherwise; short pieces are contained in $[F_N]$, by the
choice of $N$. Let $k$ be the number of long pieces, and $T'$ the number of points in them, so that $k\ell\le T'$. The
short pieces form at most $k+1$ runs of consecutive pieces. Applying \eqref{eq:close} to each long piece, with
$\tau=\frac\eps8$, and to each run of short pieces as a whole, with $\tau=\eps$, we obtain
$$S_Th(x)\le\frac\eps8T'+kC_1+\eps(T-T')+(k+1)C_1\le\frac\eps4T'+\eps(T-T')+C_1
\le\frac\eps4T+\eps\,S_T\one_{[F_N]}(x)+C_1,$$
as $2kC_1\le2C_1T'/\ell\le\frac\eps8T'$. Dividing by $T$, and letting $T\to\infty$, we obtain \eqref{eq:improve}.

\emph{Step 3.} Let $\eps_i:=2^{1-i}D$ for $i\ge0$, so that $\sum_{i\ge0}\eps_i=4D$, and let $\zeta_0:=0$. The assumption
of Step~2 is satisfied by $\zeta_0$ and $\eps_0$, since $\|g\|_\infty\le D$ and $|\lambda(g)|\le D$. If it is satisfied by
$\zeta_i$ and $\eps_i$, let $N_i$ be the integer $N$ in \eqref{eq:improve}, and let
$\zeta_{i+1}:=\zeta_i+\eps_i\one_{F_{N_i}}$; then \eqref{eq:improve} shows that it is satisfied by $\zeta_{i+1}$ and
$\eps_{i+1}=\frac{\eps_i}2$. We thus obtain a function $\zeta:=\sum_{i\ge0}\eps_i\one_{F_{N_i}}:C\to[0,4D]$ such that
$\int(g-\zeta(x_1))\,d\nu\le\lambda(g)$ for all $g\in\mathcal K$ and $\nu\in\mathcal M_C$. As the series converges
uniformly, and each of its terms vanishes outside a finite set, $\zeta(b)\to0$ as $b\to\infty$ in $C$. Let
$f(x):=-\zeta(x_1)-\frac1{x_1}$ if $x_1\in C$, and $f(x):=-2D-1$ if $x_1\notin C$; then $f\in\Lip(\Sigma,d_\alpha)$, as
$f$ is bounded and depends only on $x_1$.

Let $g\in\mathcal K$. If $\nu\in\mathcal M_C$ then $\int(f+g)\,d\nu\le\lambda(g)-\int\frac1{x_1}\,d\nu<\lambda(g)$, and if
$\nu$ is an ergodic measure which does not belong to $\mathcal M_C$, then
$\int(f+g)\,d\nu\le-D-1<\lambda(g)$. On the other hand, there are $\nu_N\in\mathcal M_C$ with
$\nu_N([F_N])\le\frac1N$ and $\int g\,d\nu_N\ge\lambda_N(g)-\frac1N$. As $\zeta(b)+\frac1b\to0$ as $b\to\infty$ in $C$,
we have $\int f\,d\nu_N\to0$ as $N\to\infty$, and so $\beta(f+g)\ge\lambda(g)$. This proves \eqref{eq:notattained}, and
completes the proof of Theorem~\ref{thm:prevalence}.\qed

\begin{remark}\label{rem:coercive}
For functions which tend to $-\infty$ at infinity the situation is different. Let $(\Sigma,\sigma)$ be transitive, and
let $f_0:\Sigma\to\mathbb R$ be locally H\"older for $d_\alpha$, with $\sup\{f_0(x):x_1=n\}\to-\infty$ as $n\to\infty$.
Then the set of those $\varphi\in\Lip(\Sigma,d_\alpha)$ for which $f_0+\varphi$ has a unique maximizing measure, supported
on a periodic orbit, is prevalent. Indeed, for each $\varphi\in\Lip(\Sigma,d_\alpha)$ there is a finite set
$A\subseteq\N$ such that $\Sigma_A$ is transitive and supports all maximizing measures for $f_0+\varphi$ (see
\cite{BF14}). 
There are only countably many such sets $A$. For each of them, the function $(f_0+\varphi)|_{\Sigma_A}$ has a unique
maximizing measure, supported on a periodic orbit, for all $\varphi$ in some prevalent set, by \cite[Thm.~1.1]{HKL26}
and the argument used in the proof of Theorem~\ref{thm:prevalence}(a). As the intersection of countably many prevalent
sets is prevalent (see \cite{HSY92}), this proves the claim.
\end{remark}

\begin{remark}\label{rem:twosided-prevalence}
Theorem~\ref{thm:prevalence} also holds for two-sided countable Markov shifts $\Sigma$, with the metric of
Remark~\ref{rem:twosided}. 
Let $\Sigma^+$ be the one-sided countable Markov shift of all sequences $(x_i)_{i\ge0}$ with $x\in\Sigma$, let
$\pi:\Sigma\to\Sigma^+$ be the projection $x\mapsto(x_i)_{i\ge0}$, and let $\rho:=\sqrt\alpha$;
the metric $d_\rho$ on $\Sigma^+$ is $(x,y)\mapsto\rho^{\min\{i\ge0:x_i\ne y_i\}}$.
By Kolmogorov's extension
theorem, the map $\nu\mapsto\nu\circ\pi^{-1}$ is a bijection from $\mathcal M(\Sigma,\sigma)$ to
$\mathcal M(\Sigma^+,\sigma)$, and we use it to identify these two sets. For $n\ge0$, choose a point in each cylinder set of $\Sigma$ defined by the coordinates from $-n$ to $n$, and for
$h\in\Lip(\Sigma,d_\alpha)$ let $h_n$ be constant on each of these sets, and equal to $h$ at the chosen point; let
$h_{-1}:=0$. As $\|h_n-h_{n-1}\|_\infty\le\alpha^n|h|$ for $n\ge1$, the function
$Ah:=\sum_{n\ge0}(h_n-h_{n-1})\circ\sigma^n$, which depends only on the coordinates $x_i$ with $i\ge0$, belongs to
$\Lip(\Sigma^+,d_\rho)$, and has the same integrals as $h$ with respect to all invariant measures. 
(In fact $h-Ah$ is a coboundary, that is, $h-Ah=\psi-\psi\circ\sigma$ for some bounded continuous function $\psi$,
cf.~\cite[Lem.~1.6]{Bow75} and \cite[Lem.~3.3]{Sar11}, though we only require the equality of the integrals.)
Similarly, for
$u\in\Lip(\Sigma^+,d_\rho)$ let $u_n$ be defined using the coordinates from $0$ to $2n$; then
$Bu:=\sum_{n\ge0}(u_n-u_{n-1})\circ\sigma^{-n}\in\Lip(\Sigma,d_\alpha)$ has the same integrals as $u$. The linear maps
$A$ and $B$ are bounded.

So if $\mathcal K\subseteq\Lip(\Sigma,d_\alpha)$ is compact, and $u$ is the function given by
Theorem~\ref{thm:prevalence}(b) for $\Sigma^+$ and the compact set $A(\mathcal K)$, then for all $h\in\mathcal K$ the
function $Bu+h$, which has the same integrals as $u+Ah$, does not have any maximizing measure. 
We say that \emph{locking holds} for a function $f$ on $\Sigma$ if there is a measure, supported on a periodic orbit,
which is the unique maximizing measure for $f+\varphi$ for all $\varphi\in\Lip(\Sigma,d_\alpha)$ with $\|\varphi\|$
sufficiently small; for functions on $\Sigma^+$ we replace $\Lip(\Sigma,d_\alpha)$ by $\Lip(\Sigma^+,d_\rho)$.
In case (a), the set $S$ of
those $u\in\Lip(\Sigma^+,d_\rho)$ for which locking does not hold is closed; it is shy, by \cite[Thm.~1.1]{HKL26} and the
proof of Theorem~\ref{thm:prevalence}(a), and it is invariant under the addition of functions all of whose integrals are
$0$, such as $ABu-u$. So if $m$ is a measure which shows that $S$ is shy, then its image under $B$ shows that
$\{h:Ah\in S\}$ is shy; this set contains all $h$ for which locking does not hold. In particular,
\cite[Thm.~1.1]{HKL26} also holds for two-sided shifts of finite type. Finally, the maps $A$ and $B$ give an alternative
proof of the two-sided version of Theorem~\ref{thm:unbounded} (cf.~Remark~\ref{rem:twosided}): if locking holds for
$Af_0+u$, where $Af_0$ is defined in the same way as $Ah$, 
and is bounded above and locally H\"older for $d_\rho$,
then it also holds for $f_0+h+B(u-Ah)$, which has the same
integrals, and is close to $f_0+h$ if $u$ is close to $Ah$.
\end{remark}

\end{document}